\documentclass[11pt,a4paper]{article}
\usepackage[T1]{fontenc}
\usepackage[utf8]{inputenc}
\usepackage[english]{babel}
\usepackage{amsmath,amssymb,amsthm}
\usepackage{newtxtext,newtxmath}
\usepackage[margin=24mm,top=20mm,bottom=22mm,headheight=22pt,headsep=16pt,footskip=24pt]{geometry}
\usepackage{microtype}
\usepackage{graphicx}
\usepackage{caption}
\usepackage{placeins}
\usepackage{xcolor}
\definecolor{ink}{HTML}{242930}
\definecolor{sectionblue}{HTML}{315E77}
\definecolor{questionback}{HTML}{F4F8FC}
\definecolor{questionframe}{HTML}{377EB8}
\definecolor{answerback}{HTML}{F4FAF5}
\definecolor{answerframe}{HTML}{45945B}
\usepackage{titlesec}
\titleformat{\section}{\large\bfseries\color{sectionblue}}{\thesection}{0.7em}{}
\titleformat{\subsection}{\normalsize\bfseries}{\thesubsection}{0.7em}{}
\titleformat{\subsubsection}{\normalsize\bfseries}{}{0pt}{}
\titlespacing*{\section}{0pt}{2.0ex plus .5ex minus .3ex}{0.8ex}
\titlespacing*{\subsection}{0pt}{1.8ex plus .4ex minus .2ex}{0.6ex}
\usepackage{fancyhdr}
\renewcommand{\headrulewidth}{0.3pt}
\renewcommand{\headrule}{\hbox to\headwidth{\color{sectionblue!45}\leaders\hrule height\headrulewidth\hfill}}
\fancypagestyle{plain}{\fancyhf{}\fancyfoot[C]{\thepage}\renewcommand{\headrulewidth}{0pt}}
\usepackage[most]{tcolorbox}
\tcbset{enhanced,breakable,sharp corners,boxrule=0.45pt,
  left=7pt,right=7pt,top=6pt,bottom=6pt,before skip=9pt,after skip=9pt}
\usepackage{enumitem}
\setlist{topsep=4pt,itemsep=2pt,parsep=0pt,leftmargin=1.6em}
\usepackage{needspace}
\usepackage{fancyvrb}
\usepackage[unicode,colorlinks=true,hypertexnames=false,linkcolor=sectionblue,citecolor=sectionblue,urlcolor=sectionblue]{hyperref}
\hypersetup{pdftitle={Countably Compact Hausdorff Extensions of Regular Spaces},
  pdfsubject={Countable compactness, ultrafilters},
  pdfauthor={Alexander V. Osipov}}
\newtheorem{theorem}{Theorem}
\newtheorem{lemma}[theorem]{Lemma}
\newtheorem{corollary}[theorem]{Corollary}
\newtheorem{question}{Question}
\theoremstyle{definition}
\newtheorem*{definition}{Definition}
\theoremstyle{remark}

\newcommand{\N}{\mathbb N}
\newcommand{\cl}[1]{\overline{#1}}
\newcommand{\uu}{\mathcal U}
\newcommand{\tauX}{\tau(X)}
\makeatletter
\renewcommand{\l@section}{\@dottedtocline{1}{0em}{1.4em}}
\renewcommand{\l@subsection}{\@dottedtocline{2}{1.4em}{2.0em}}
\makeatother
\begin{document}
\color{ink}
\thispagestyle{plain}
\begin{center}
{\fontsize{18}{21}\selectfont\bfseries
Countably Compact Hausdorff Extensions\\[0.15em]
of Regular Spaces\par}
\vspace{0.8em}
{\normalsize Alexander V. Osipov\footnote{Email:
\href{mailto:OAB@list.ru}{\texttt{OAB@list.ru}}.}\par}
\vspace{0.35em}
{\small\itshape Krasovskii Institute of Mathematics and Mechanics, Ural Federal University,
Yekaterinburg, Russia\par}
\end{center}
\vspace{0.4em}
\begin{list}{}{\setlength{\leftmargin}{14pt}\setlength{\rightmargin}{14pt}}
\item[]\small\textbf{\color{sectionblue}Abstract.}
We prove that every regular $T_1$ space admits a dense embedding into
a countably compact Hausdorff space. More generally, it suffices that
any two separated countable subsets admit disjoint open neighborhoods.
The extension is constructed from admissible ultrafilters with countable
supports. A diagonal lemma ensures countable compactness, and the
separation property yields Hausdorffness. 
\end{list}
\vspace{-0.2em}
{\small\noindent\textbf{\color{sectionblue}Keywords.}
countably compact space; Hausdorff extension; regular space;
ultrafilter; dense embedding.\par}
\vspace{0.45em}
\tableofcontents
\section*{Introduction}
\addcontentsline{toc}{section}{Introduction}

For a Tychonoff space, a dense embedding into a compact Hausdorff space is
provided by the Stone--\v{C}ech compactification.  Banakh, Bardyla, and Ravsky
asked whether every regular space embeds into a countably compact Hausdorff
space \cite[Problem~2]{BBR}.  The separation axiom required of the extension
matters: the same paper exhibits a regular first-countable space that cannot
be embedded into any countably compact Urysohn space.  Below we construct a
Hausdorff extension.

\begin{tcolorbox}[colback=questionback,colframe=questionframe]
\begin{question}[Banakh, Bardyla, and Ravsky~\cite{BBR}]
Does every regular space embed into a countably compact
Hausdorff space?
\end{question}
\end{tcolorbox}

Write $\tauX$ for the topology on $X$.  All closures of subsets of $X$
are taken in $X$.  The term \emph{countable} includes finite sets.
Subsets $A,B\subseteq X$ are called \emph{separated} if
\[
 A\cap\cl B=\cl A\cap B=\varnothing.
\]
Consider the following condition:
\begin{equation}
\begin{gathered}
\text{Any two separated countable subsets of $X$ have}\\
\text{disjoint open neighborhoods.}
\end{gathered}
\tag{S}\label{sep}
\end{equation}

\begin{tcolorbox}[colback=answerback,colframe=answerframe]
\begin{theorem}\label{main}
Every Hausdorff space $X$ satisfying \eqref{sep} admits a dense embedding
into a countably compact Hausdorff space.
\end{theorem}
\end{tcolorbox}

\begin{lemma}\label{reg}
Every regular $T_1$ space satisfies \eqref{sep}.
\end{lemma}
\begin{proof}
Let $A=\{a_i:i\ge 1\}$ and $B=\{b_j:j\ge 1\}$ be nonempty countable
separated sets; repetitions are allowed.  Since $A\cap\cl B=\varnothing$
and $B\cap\cl A=\varnothing$, regularity gives open neighborhoods
$V_i\ni a_i$ and $W_j\ni b_j$ such that
\[
 \cl{V_i}\cap B=\varnothing,
 \qquad
 \cl{W_j}\cap A=\varnothing.
\]
Set
\[
 V=\bigcup_{i\ge1}\left(V_i\setminus\bigcup_{j\le i}\cl{W_j}\right),
 \qquad
 W=\bigcup_{j\ge1}\left(W_j\setminus\bigcup_{i<j}\cl{V_i}\right).
\]
Both sets are open.  Every $a_i$ belongs to the $i$th summand of $V$,
and every $b_j$ to the $j$th summand of $W$.  The summands indexed by $i,j$
are disjoint: if $j\le i$, the first avoids $\cl{W_j}$; if $i<j$, the
second avoids $\cl{V_i}$.  Thus $A\subseteq V$, $B\subseteq W$, and
$V\cap W=\varnothing$.  The case where either set is empty is immediate.
\end{proof}

\section{A diagonal lemma for ultrafilter sums}
\begin{definition}
An ultrafilter $p$ on the underlying set of $X$ is called \emph{admissible}
if it contains a countable set $S_p$ and satisfies
\begin{equation}
\begin{gathered}
 U\in p\cap\tauX,
 \quad T\subseteq X\setminus U,
 \quad |T|\le\aleph_0
 \\
 \Longrightarrow\quad
 \exists A\in p\quad(A\subseteq U\ \text{and}\ \cl A\cap T=\varnothing).
\end{gathered}
\tag{$*$}\label{adm}
\end{equation}
In this condition $A$ may be replaced by $A\cap S_p$; hence $A$ may
always be chosen countable.
\end{definition}

\begin{lemma}\label{diag}
Let $p_n$, $n\ge 1$, be admissible ultrafilters.  Suppose that every
$t\in X$ has an open neighborhood $O_t$ such that
\begin{equation}
 \bigl|\{n:O_t\in p_n\}\bigr|<\aleph_0.
 \label{escape}
\end{equation}
For every free ultrafilter $\uu$ on $\N=\{1,2,\ldots\}$, the ultrafilter
$r$ defined by
\begin{equation}
 H\in r\quad\Longleftrightarrow\quad\{n:H\in p_n\}\in\uu
 \label{sum}
\end{equation}
is admissible.
\end{lemma}
\begin{proof}
Formula \eqref{sum} defines an ultrafilter because the assignment
$H\mapsto\{n:H\in p_n\}$ preserves complements and finite intersections.
Furthermore, the countable set $S=\bigcup_{n\ge1}S_{p_n}$ belongs to $r$.

Fix an open $U\in r$ and a countable $T\subseteq X\setminus U$.
If $T=\varnothing$, take $A=U\cap S\in r$.
Otherwise, write $T=\{t_i:i\ge1\}$, repeating elements if necessary, and put
\[
 J=\{n:U\in p_n\}\in\uu.
\]
For each $n\in J$, admissibility of $p_n$ yields a countable $B_n\in p_n$
such that
\[
 B_n\subseteq U,
 \qquad \cl{B_n}\cap T=\varnothing.
\]
We now thin out the $B_n$ so that the closure of their union also avoids $T$.
By \eqref{escape}, we can choose strictly increasing positive integers
$N_k$ ($k\ge1$) such that
\[
  n\ge N_k,\ i\le k\quad\Longrightarrow\quad O_{t_i}\notin p_n.
\]
For every $n\in J$ define
\[
 A_n=
 \begin{cases}
 B_n, & n<N_1,\\[2pt]
 B_n\setminus\displaystyle\bigcup_{i\le k}O_{t_i},
       & N_k\le n<N_{k+1}.
 \end{cases}
\]
Each $A_n$ belongs to $p_n$: for $n$ in the $k$th interval, none of the
finitely many sets $O_{t_i}$, $i\le k$, belongs to $p_n$.
Consequently,
\[
 A=\bigcup_{n\in J}A_n\subseteq U
\]
belongs to $r$, because $A_n\subseteq A$ and $A_n\in p_n$ for every $n\in J$.

Fix $i\ge1$.  If $n\in J$ and $n\ge N_i$, then
$A_n\cap O_{t_i}=\varnothing$.  For the finitely many $n\in J$ with
$n<N_i$, we have $t_i\notin\cl{A_n}\subseteq\cl{B_n}$.
Therefore
\[
 O_{t_i}\setminus
 \bigcup_{\substack{n\in J\\n<N_i}}\cl{A_n}
\]
is an open neighborhood of $t_i$ disjoint from $A$.  Hence
$\cl A\cap T=\varnothing$, proving \eqref{adm} for $r$.
\end{proof}

\section{The extension and its properties}
\begin{proof}[Proof of Theorem~\ref{main}]
Declare two admissible ultrafilters $p,q$ equivalent if
$p\cap\tauX=q\cap\tauX$.  Let $Y$ be the set of equivalence classes.
For each open $U\subseteq X$ put
\[
 \widehat U=\{[p]\in Y:U\in p\}.
\]
This does not depend on the representative of $[p]$.  Since
$\widehat X=Y$ and
$\widehat U\cap\widehat V=\widehat{U\cap V}$, the family
$\{\widehat U:U\in\tauX\}$ is a base for a topology on $Y$.

\smallskip
\noindent\emph{Dense embedding.}
For each $x\in X$, the principal ultrafilter $p_x$ is admissible:
whenever $x\in U$ and $T\subseteq X\setminus U$, one may take
$A=\{x\}$, which is closed because $X$ is $T_1$.
Define $e(x)=[p_x]$.  The map $e$ is injective since $X$ is Hausdorff.
The identity $e^{-1}(\widehat U)=U$ shows that $e$ is continuous and
open onto its image.  Every nonempty basic open set $\widehat U$ contains
$e(x)$ for some $x\in U$, proving that $e(X)$ is dense in $Y$.

\smallskip
\noindent\emph{Hausdorffness.}
Take distinct points $[p],[q]\in Y$.  Interchanging $p$ and $q$ if
necessary, choose an open $U\in p$ with $U\notin q$.
Then
\[
 T=S_q\setminus U\in q
\]
is countable.  By admissibility of $p$, there exists a countable
$A\in p$ such that $A\subseteq U$ and $\cl A\cap T=\varnothing$.
Also $A\cap\cl T=\varnothing$, because $X\setminus U$ is closed and
contains $T$.  The sets $A$ and $T$ are thus separated.
By \eqref{sep}, they have disjoint open neighborhoods $V\supseteq A$
and $W\supseteq T$.  As $V\in p$ and $W\in q$, the disjoint basic open
sets $\widehat V$ and $\widehat W$ separate $[p]$ and $[q]$.

\smallskip
\noindent\emph{Countable compactness.}
Since $Y$ is Hausdorff, it is enough to show that every countably
infinite subset has an accumulation point.  Let
$\{y_n:n\ge1\}\subseteq Y$ consist of pairwise distinct points, and
choose admissible representatives $y_n=[p_n]$.
If this set has an accumulation point in $e(X)$, there is nothing to
prove.  Otherwise, for every $t\in X$ there exists a basic neighborhood
$\widehat{O_t}$ of $e(t)$ that meets $\{y_n:n\ge1\}$ in only finitely
many points.  Equivalently, \eqref{escape} holds.

Choose a free ultrafilter $\uu$ on $\N$.  By Lemma~\ref{diag}, the
ultrafilter $r$ defined by \eqref{sum} is admissible, so $[r]\in Y$.
For any basic neighborhood $\widehat V$ of $[r]$, we have
\[
 \{n:y_n\in\widehat V\}
 =\{n:V\in p_n\}\in\uu.
\]
The right-hand set is infinite because $\uu$ is free.  Thus every
neighborhood of $[r]$ meets $\{y_n:n\ge1\}$ in infinitely many points,
so $[r]$ is an accumulation point.  This proves that $Y$ is countably
compact.
\end{proof}

\begin{corollary}
Every regular $T_1$ space admits a dense embedding into a countably
compact Hausdorff space.
\end{corollary}
\begin{proof}
Apply Lemma~\ref{reg} and Theorem~\ref{main}.
\end{proof}

\appendix

\section*{AI best practices}
\addcontentsline{toc}{section}{AI best practices}
AI assistance was used in the preparation and revision of the
mathematical exposition and Lean code.

\end{document}